\documentclass[11pt]{amsart}
\usepackage{amsmath,amssymb,amsthm}
\usepackage[margin=1in]{geometry}
\usepackage{enumitem}
\usepackage[colorlinks=true,linkcolor=blue,citecolor=blue,urlcolor=blue]{hyperref}

\newtheorem{theorem}{Theorem}[section]
\newtheorem{proposition}[theorem]{Proposition}
\newtheorem{lemma}[theorem]{Lemma}
\theoremstyle{remark}
\newtheorem{remark}[theorem]{Remark}
\numberwithin{equation}{section}

\newcommand{\hf}{\widehat f}
\newcommand{\hg}{\widehat g}
\newcommand{\hpsi}{\widehat\psi}
\newcommand{\bpsi}{\overline\psi}
\newcommand{\hrho}{\widehat\rho}
\newcommand{\hlam}{\widehat\lambda}
\newcommand{\cL}{\mathcal L}
\newcommand{\cB}{\mathcal B}
\newcommand{\cM}{\mathcal M}
\newcommand{\sumsf}{\sideset{}{'}\sum}
\newcommand{\sumfl}{\sideset{}{^\flat}\sum}
\newcommand{\sumst}{\sideset{}{^*}\sum}
\newcommand{\jac}[2]{\Big(\frac{#1}{#2}\Big)}
\newcommand{\one}{\mathbf 1}

\title[Half-integral weight coefficients over primes]{Improved bilinear forms in the Fourier coefficients of
half-integral weight cusp forms}
\author{Aritra Ghosh}
\address{Aritra Ghosh, TAN group, \'Ecole Polytechnique F\'ed\'erale de Lausanne (EPFL), \linebreak MA C3 634, B\^atiment MA, Station 8,
1015 Lausanne, Switzerland}
\email{aritrajp30@gmail.com}

\begin{document}

\begin{abstract}
Let $f$ be a holomorphic cusp form of weight $k=\ell+\frac12$ where $\ell\ge2$, $\ell\in\mathbb Z$, for $\Gamma_0(N)$
with $N\equiv0\bmod4$, having normalized Fourier coefficients $f_n$. Also let $\psi\bmod c$ be a primitive character
where $c\equiv0\bmod N$. Duke and Iwaniec proved (see \cite{DI90}) that
$\sum_{p\le X}\psi(p)f_p\ll X^{155/156+\varepsilon}$. In this article we improve this exponent to $31/32$. The main new input is a Type~I estimate, which improves some of the estimates of the bilinear forms discussed in \cite{DI90},
\cite{DI91}. Also in this article we prove the self-dual form conjectured in (3) of \cite{DI91} in the ranges $Y\le X^{1/4}$ and $X\le Y^{1/4}$ (for sequences supported on integers co-prime to a fixed number depending on $f$), and we show that the condition that $n$ is square-free in this conjecture cannot be removed.
\end{abstract}

\maketitle

\section{Introduction}

Among the most interesting and centrally studied arithmetic functions are the Fourier coefficients of holomorphic modular
forms for a congruence group. If the form has integral weight, then we know that its normalized Fourier coefficients,
restricted to integers co-prime to the level, can be written as a finite linear combination of multiplicative functions,
namely the eigenvalues of the Hecke operators of the congruence group. But for half-integral weight forms we do not have
such a well developed theory. The Hecke operators $T(p^2)$ only relate the coefficients at $np^2$, $n$ and $n/p^2$, and the
normalized Fourier coefficients along square-free numbers are still mysterious: they are not multiplicative unless they are
zero. By Waldspurger's theorem \cite{Wa}, for a Hecke-eigenform their squares are essentially central values of quadratic
twists of an $L$-function, but their signs are not understood.

On the other hand this gives us an opportunity to study their sums over primes. For an integral weight Hecke-eigenform with
normalized eigenvalues $\lambda(n)$, a bound of the type $\displaystyle\sum_{p\le X}\lambda(p)\ll X^{1-\delta}$ with $\delta>0$ would give
a zero-free strip $\operatorname{Re}s>1-\delta$ for the corresponding $L$-function, which is far out of reach. For half-integral
weight forms there is no Euler product, so the sum over primes is not related to the zero-free region of an $L$-function.
Indeed Duke and Iwaniec proved (see \cite{DI90}, and also \cite{DI91}), by Vinogradov's method together with estimates for
bilinear forms in the Fourier coefficients, that for the characters $\psi$ described below
\[
\sum_{p\le X}\psi(p)f_p\ll X^{\frac{155}{156}+\varepsilon}.
\]
This gives quantitative evidence for the above mysterious phenomenon. Recently Dunn \cite{Du} proved the analogous result for
cubic metaplectic cusp forms. In this article we improve the exponent of Duke and Iwaniec, and also some of the bilinear
estimates behind it.

Let $f$ be a holomorphic cusp form of weight $k=\ell+\frac12$ with $\ell\ge2$, $\ell\in\mathbb Z$, for $\Gamma_0(N)$ where
$N\equiv0\bmod 4$, with character $\chi$ (see \S\ref{sec:half}), having Fourier expansion
\begin{equation}\label{eq:fourier}
f(z)=\sum_{n=1}^{\infty}\hf_n\,e(nz),\qquad \hf_n=n^{(k-1)/2}f_n ,
\end{equation}
so that $\sum_{n\le X}|f_n|^2\ll X$ (Lemma~\ref{lem:mean}). Also let $c\equiv0\bmod N$, let $\psi$ be a character modulo $c$,
and put
\[
\hpsi(n)=\sum_{d\bmod c}\psi(d)\,e\Big(\frac{dn}{c}\Big);
\]
when $\psi$ is primitive we have $\hpsi(n)=\bpsi(n)\hpsi(1)$ with $|\hpsi(1)|=c^{1/2}$. Then we will show that:

\begin{theorem}\label{thm:primes}
Let $\psi$ be a primitive character modulo $c$. For $X\ge2$, we have
\[
\sum_{p\le X}\psi(p)f_p\ll_{f,c,\varepsilon}X^{\frac{31}{32}+\varepsilon}.
\]
\end{theorem}
\noindent
This will follow from the following:

\begin{theorem}\label{thm:vonmangoldt}
With the hypotheses of Theorem~\ref{thm:primes},
\[
\sum_{n\le X}\Big(1-\frac nX\Big)\psi(n)\Lambda(n)\hf_n\ll_{f,c,\varepsilon}X^{\frac{k+1}{2}-\frac1{16}+\varepsilon}.
\]
\end{theorem}

The corresponding saving in \cite{DI90} is $X^{-1/52}$. The new input is the following Type~I estimate, in which $\psi$ need
not be primitive.

\begin{theorem}\label{thm:typeI}
Let $f\in S_k(N,\chi)$, $k=\ell+\frac12$, $\ell\ge2$, let $\psi$ be a character modulo $c\equiv0\pmod N$, and let
$1\le R\le X$. For any complex numbers $a_r$ supported on square-free $r\le R$ with $(r,c)=1$,
\[
\sum_{n\le X}(X-n)\,\hpsi(n)\hf_n\sum_{\substack{r\mid n\\ r\le R}}a_r
\ll_{f,\varepsilon}c^2\,\|a\|\big(R^{1/2}+\min(R,X^{1/2})\big)X^{\frac{k+1}2}(cX)^{\varepsilon},
\]
where $\|a\|^2=\sum_r|a_r|^2$.
\end{theorem}

The estimate \cite[Theorem 3]{DI90} has $R^{1/2}X^{1/4}$ in place of $R^{1/2}+\min(R,X^{1/2})$. For $|a_r|\ll1$ and fixed $c$
the trivial bound for the left side is $X^{(k+3)/2+\varepsilon}$, so \cite[Theorem 3]{DI90} is non-trivial for
$R\ll X^{3/4-\varepsilon}$ while Theorem~\ref{thm:typeI} is non-trivial for $R\ll X^{1-\varepsilon}$, with a saving of at least
$(X/R)^{1/2}$.

To prove Theorem~\ref{thm:typeI} we follow \cite{DI90}. First we use the summation formula (Proposition~\ref{prop:summation})
to transform the sum over the multiples of $r$ into a dual sum, where the coefficients $f_m$ are twisted by the Jacobi
symbols $(\frac ms)$ with $s\mid r$. Then we estimate this dual bilinear form in Proposition~\ref{prop:dual}. Here we combine
the large sieve for real characters of Heath-Brown \cite{HB} (Lemma~\ref{lem:HB}) with a stronger Ramanujan bound on average
for the coefficients $f_{m_0d^2e^2}$ (Lemma~\ref{lem:ram}), which we get from the Shimura lift and Deligne's theorem. This
replaces \cite[Lemma 1]{DI90}, where a mean value estimate of Jutila is used. Then Theorem~\ref{thm:vonmangoldt} follows from
Vaughan's identity as in \cite[\S8]{DI90}. Finally, to get Theorem~\ref{thm:primes} from Theorem~\ref{thm:vonmangoldt} we use
the Rankin--Selberg method in short intervals (Lemma~\ref{lem:RS}) instead of the inequality $|S|^3\le8FG$ of
\cite[\S8]{DI90}. Both inputs are needed for the exponent $\frac{31}{32}$: Theorem~\ref{thm:vonmangoldt} with the argument of
\cite{DI90} alone gives $1-\frac1{48}$, and the saving of \cite{DI90} with Lemma~\ref{lem:RS} gives $1-\frac1{104}$ (see
Remark~\ref{rem:exponents}).

\begin{remark}\label{rem:selfdual}
The bilinear forms in \cite{DI90} come from the following estimate. If $\{a_m\}$ is a sequence of complex numbers supported on
square-free integers co-prime to some $N_f$ depending on $f$, then \cite[(3)]{DI90}
\[
\sum_{n\le X}\Big|\sum_{m\le Y}a_mf_{mn}\Big|^2\ll(X+X^{1/2}Y^2)(XY)^{\varepsilon}\|a\|^2 .
\]
Duke and Iwaniec conjectured (see (3) of \cite{DI91}, and also \cite[\S1]{DI90}) that if we take $n$ only square-free, then we
should have the following self-dual form:
\begin{equation}\label{eq:selfdual}
\sumsf_{n\le X}\Bigg|\sumsf_{m\le Y}a_mf_{mn}\Bigg|^2\ll_{\varepsilon,f}(X+Y)(XY)^{\varepsilon}\|a\|^2,
\end{equation}
where the $\sumsf$ denotes that the sum is taken over the square-free integers only. Up to $(XY)^{\varepsilon}$ this is best
possible, and it is the half-integral weight analogue of the large sieve inequality. Notice that for an integral weight Hecke-eigenform with normalized eigenvalues $\lambda(n)$ the analogue of \eqref{eq:selfdual} is false: taking
$a_m=\overline{\lambda(m)}$ on square-free $m\le Y$ co-prime to the level and $n$ prime in $(Y,X]$, the left side is of size
$XY(\log X)^{-1}\|a\|^2$ for $Y\le X/2$, which is the trivial bound. We do not need \eqref{eq:selfdual} to prove our theorems.
In Section~\ref{sec:selfdual} we show the following:
\end{remark}

\begin{proposition}\label{prop:partial}
Let $\{a_m\}$ be supported on square-free $m\le Y$ with $(m,N_f)=1$. Then
\[
\sumfl_{n\le X}\Big|\sum_{m}a_mf_{mn}\Big|^2\ll(XY)^{\varepsilon}\min\big\{XY,\;X+X^{1/2}Y^2,\;Y+Y^{1/2}X^2\big\}\|a\|^2,
\]
where the $\sumfl$ denotes that $n$ runs over the square-free integers co-prime to $N_f$. In particular \eqref{eq:selfdual}
holds for such $\{a_m\}$ if $Y\le X^{1/4}$ or $X\le Y^{1/4}$.
\end{proposition}

Also we show in Remark~\ref{rem:sqfree} that in \eqref{eq:selfdual} one cannot remove the condition that $n$ is square-free.
So any proof of \eqref{eq:selfdual} for $Y\ge X^{1/2+\delta}$ has to use this condition in an essential way.

\textbf{Notation.} We write $A\ll B$ or $A=O(B)$ if $|A|\le C|B|$ for a constant $C>0$ depending at most on $f,c,\varepsilon$,
where the constant $C$ is not necessarily the same at each occurrence. Also the $\sumsf$ denotes the sum
over square-free integers, the $\sumst$ denotes the sum over positive odd square-free integers.
\subsection*{Acknowledgements}
 The author is grateful to EPFL for an excellent research environment. The author is supported by the project ``10003145 -- Equidistribution in Number Theory''. The present version was checked for correctness by Claude. No AI was used for any of the mathematical content.

\section{Preliminaries}

\subsection{General results}

\begin{lemma}[Heath-Brown {\cite[Theorem 1]{HB}}]\label{lem:HB}
Let $M,S\ge1$ and let $(\alpha_m)$ be complex numbers. Then
\[
\sumst_{s\le S}\Big|\sumst_{m\le M}\alpha_m\jac ms\Big|^2\ll_\varepsilon(MS)^{\varepsilon}(M+S)\sumst_{m\le M}|\alpha_m|^2,
\]
where $\sumst$ denotes summation over positive odd square-free integers and $\jac ms$ is the Jacobi symbol.
\end{lemma}

\begin{lemma}\label{lem:bessel}
Let $\nu>0$.
\begin{enumerate}[label=\textup{(\roman*)}]
\item $J_\nu(y)\ll_\nu\min(y^\nu,y^{-1/2})$ for $y>0$.
\item For $\alpha,\beta,\sigma>0$,
\[
\frac1{2\pi i}\int_{(\sigma)}e^{\alpha z-\beta/z}z^{-\nu-1}\,\mathrm{d}z=\Big(\frac\alpha\beta\Big)^{\nu/2}J_\nu\big(2\sqrt{\alpha\beta}\big),
\]
and for real $\gamma$, $\frac1{2\pi i}\int_{(\sigma)}e^{\gamma z}z^{-2}\,\mathrm{d}z=\max(\gamma,0)$.
\item For $0<\sigma<\nu$ and $y>0$,
\[
J_\nu(2y)=\frac1{4\pi i}\int_{(\sigma)}G_\nu(v)\,y^v\,\mathrm{d}v,\qquad
G_\nu(v)=\frac{\Gamma\big(\frac{\nu-v}2\big)}{\Gamma\big(\frac{\nu+v}2+1\big)},
\]
and $G_\nu(v)\ll_{\nu,\sigma}(1+|\operatorname{Im}v|)^{-1-\sigma}$ on $\operatorname{Re}v=\sigma$.
\end{enumerate}
\end{lemma}

\begin{proof}
See \cite{DI90}.
\end{proof}

\subsection{Half-integral weight}\label{sec:half}
For $z\ne0$ and real $\kappa$ we put $z^\kappa=\exp(\kappa\log|z|+i\kappa\arg z)$ with $\arg z\in(-\pi,\pi]$. For odd $d$ let
\[
\varepsilon_d=1\ \text{ if }d\equiv1\ (\mathrm{mod}\ 4),\qquad \varepsilon_d=i^{2k}\ \text{ if }d\equiv-1\ (\mathrm{mod}\ 4),
\]
and let $\jac cd$ be the extended quadratic residue symbol of \cite{Sh}; for $c>0$ and odd $d$ it is the Jacobi symbol
$\big(\frac c{|d|}\big)$. A form $f\in S_k(N,\chi)$ is a holomorphic function on the upper half-plane $\mathbb H$ with
$|f(z)|y^{k/2}$ bounded and
\begin{equation}\label{eq:transf}
f(\gamma z)=\chi(\delta)\overline{\varepsilon}_\delta\jac c\delta(cz+\delta)^kf(z)\qquad\text{for }
\gamma=\begin{pmatrix}\alpha&\beta\\ c&\delta\end{pmatrix}\in\Gamma_0(N).
\end{equation}
Taking $\gamma=-I$ shows that $S_k(N,\chi)=0$ unless $\chi(-1)=1$, which we assume. Since $2k$ is odd, $i^{4k}=-1$, and one
checks directly from the definition that for odd $d,d_1,d_2$
\begin{equation}\label{eq:eps}
\varepsilon_{d_1d_2}=(-1)^{\frac{d_1-1}2\frac{d_2-1}2}\varepsilon_{d_1}\varepsilon_{d_2},\qquad
\overline\varepsilon_{-d}=i^{-2k}\varepsilon_d,\qquad \varepsilon_d(-1)^{\frac{d-1}2}=\overline\varepsilon_d .
\end{equation}
We shall also use two standard properties of the Jacobi symbol. If $c>0$, $4\mid c$, and $D,D'$ are positive odd integers
co-prime to $c$ with $D\equiv D'\pmod c$, then
\begin{equation}\label{eq:jacperiod}
\jac cD=\jac c{D'};
\end{equation}
indeed, writing $c=2^ac'$ with $c'$ odd, $\jac{c'}D=\jac D{c'}(-1)^{\frac{c'-1}2\frac{D-1}2}$ depends only on $D$ modulo
$4c'$, and $\jac2D^a$ depends only on $D$ modulo $8$ and is trivial for even $a$. If $s,D$ are positive, odd and co-prime then
\begin{equation}\label{eq:QR}
\jac sD=\jac Ds(-1)^{\frac{s-1}2\frac{D-1}2}.
\end{equation}
Now for $f\in S_k(N,\chi)$ we write
\[
f(z)=\sum_{n\ge1}\hf_n\,e(nz),\qquad\hf_n=n^{(k-1)/2}f_n .
\]
Then we have the following:

\begin{lemma}\label{lem:mean}
For $X\ge1$ and real $\alpha$,
\[
\sum_{n\le X}|\hf_n|^2\ll X^{k},\qquad\sum_{n\le X}|f_n|^2\ll X,\qquad\sum_{n\le X}\hf_n\,e(\alpha n)\ll X^{k/2}\log2X,
\]
the last bound being uniform in $\alpha$.
\end{lemma}

\begin{proof}
See \cite[(14), (28), (15)]{DI90}.
\end{proof}

\noindent
Also the normalized Fourier coefficients satisfy a stronger Ramanujan bound on average:

\begin{lemma}\label{lem:ram}
Let $f\in S_k(N,\chi)$ with $k=\ell+\frac12$, $\ell\ge2$. Let $d\mid N^\infty$, let $e\ge1$ with $(e,N)=1$, and let $Y\ge1$.
Then
\[
\sum_{\substack{m_0\le Y\\ m_0\text{ square-free}}}|f_{m_0d^2e^2}|^2\ll_f\tau(e^2)^2d^2Y .
\]
\end{lemma}

\begin{proof}
The Hecke operators $T(p^2)$, $p\nmid N$, commute and are normal on the finite-dimensional space $S_k(N,\chi)$ \cite{Sh}, so
$f$ is a finite linear combination, with coefficients depending only on $f$, of common eigen-functions, and by the
Cauchy-Schwarz's inequality it suffices to treat such an eigen-function $g=\sum\hg_ne(nz)\ne0$, with $T(p^2)g=\omega_pg$. By
\cite[Theorem 1.7]{Sh},
\begin{equation}\label{eq:hecke}
\omega_p\hg_n=\hg_{p^2n}+\chi_1(p)\jac np p^{\ell-1}\hg_n+\chi(p)^2p^{2\ell-1}\hg_{n/p^2},
\end{equation}
where $\chi_1=\chi\big(\frac{-1}{\cdot}\big)^\ell$ and $\hg_x=0$ for $x\notin\mathbb Z$. Fix $p\nmid N$ and $n$ with
$p^2\nmid n$, and put $u_j=\hg_{p^{2j}n}$. Then \eqref{eq:hecke} with $n$ replaced by $p^{2j}n$ reads
$u_1=\big(\omega_p-\chi_1(p)\jac np p^{\ell-1}\big)u_0$ for $j=0$ and $u_{j+1}=\omega_pu_j-\chi(p^2)p^{2\ell-1}u_{j-1}$ for
$j\ge1$, that is,
\[
\sum_{j\ge0}u_jx^j=u_0\,\frac{1-\chi_1(p)\jac np p^{\ell-1}x}{1-\omega_px+\chi(p)^2p^{2\ell-1}x^2}.
\]
Choose $n_0=tn_1^2$ with $t$ square-free and $\hg_{n_0}\ne0$. The Shimura lift of $g$ attached to $t$ is then a non-zero form
of weight $2\ell$ and character $\chi^2$ on a congruence group $\Gamma_0(N')$; it is a cusp form because $\ell\ge2$, and it is
an eigenfunction of the Hecke operators $T(p)$, $p\nmid N$, with eigenvalue $\omega_p$ \cite{Sh,Ni,Ci}. By Deligne's theorem
\cite{De}, $1-\omega_px+\chi(p)^2p^{2\ell-1}x^2=(1-\alpha_px)(1-\beta_px)$ with $|\alpha_p|=|\beta_p|=p^{\ell-1/2}$. Writing
$h_j=\sum_{i=0}^j\alpha_p^i\beta_p^{j-i}$, so that $|h_j|\le(j+1)p^{j(\ell-\frac12)}$, we get
$u_j=u_0\big(h_j-\chi_1(p)\jac np p^{\ell-1}h_{j-1}\big)$ and hence
\[
|\hg_{p^{2j}n}|\le(2j+1)p^{j(\ell-\frac12)}|\hg_n|,\qquad\text{i.e.}\qquad|g_{p^{2j}n}|\le\tau(p^{2j})|g_n|
\]
for the normalized coefficients $g_n=n^{-(k-1)/2}\hg_n$, since $\frac{k-1}2=\frac\ell2-\frac14$.

Now let $n=m_0d^2$ with $m_0$ square-free and $d\mid N^\infty$. If $p\mid e$ then $p\nmid N$, so $p\nmid d$ and $p^2\nmid n$;
this remains true after multiplying $n$ by even powers of primes other than $p$. Induction on the number of prime factors of
$e$ gives $|g_{m_0d^2e^2}|\le\tau(e^2)|g_{m_0d^2}|$. Therefore the sum in the lemma is, for $g$ in place of $f$, at most
$\tau(e^2)^2\sum_{n\le Yd^2}|g_n|^2\ll\tau(e^2)^2d^2Y$ by Lemma~\ref{lem:mean}.
\end{proof}
\noindent
For a function $u:\mathbb Z\to\mathbb C$ of at most polynomial growth we write
\[
f(z;u)=\sum_{n\ge1}u(n)\hf_n\,e(nz),\qquad z\in\mathbb H.
\]
Now let $c\equiv0\pmod N$, $c>0$, let $\psi$ be a character modulo $c$, and for $(d,c)=1$ consider
\begin{equation}\label{eq:rho}
\rho_c(d)=\bpsi(-d)\chi(d)\varepsilon_d\jac cd,
\end{equation}
where $d$ is represented by a positive integer; by \eqref{eq:jacperiod} and $4\mid c$ this depends only on $d$ modulo $c$. Put
$\rho_c(d)=0$ if $(d,c)>1$, and for odd $s\ge1$ let $\lambda_s(d)=\overline\varepsilon_s\jac ds$. Their finite Fourier
transforms are
\[
\hrho_c(m)=\sum_{d\bmod c}\rho_c(d)\,e\Big(\frac{dm}c\Big),\qquad\hlam_s(m)=\sum_{d\bmod s}\lambda_s(d)\,e\Big(\frac{dm}s\Big),
\]
and, as in Section 1, $\hpsi(m)=\sum_{d\bmod c}\psi(d)e(dm/c)$. Then clearly $|\hrho_c(m)|\le c$. If $s$ is odd and square-free,
$\jac\cdot s$ is a primitive character modulo $s$, so that
\begin{equation}\label{eq:gauss}
\hlam_s(m)=\theta_s\,s^{1/2}\jac ms\quad\text{for all }m\in\mathbb Z,\qquad|\theta_s|=1,
\end{equation}
where $\theta_s$ depends only on $s$. Then we have the following:

\begin{proposition}[The functional equation]\label{prop:FE}
For $z\in\mathbb H$,
\[
f(z;\hpsi)=(cz)^{-k}f\Big(-\frac1{c^2z};\hrho_c\Big).
\]
\end{proposition}

\begin{proof}
See \cite[(19)]{DI90}.
\end{proof}

\begin{proposition}\label{prop:progression}
Let $r\ge1$ with $(r,c)=1$. For $z\in\mathbb H$,
\[
\sum_{n\equiv0\,(r)}\hpsi(n)\hf_n\,e(nz)=\frac1r\sum_{s\mid r}\chi(s)\bpsi^{\,2}(s)(csz)^{-k}
f\Big(-\frac1{c^2s^2z};\hrho_c\hlam_s\Big).
\]
\end{proposition}

\begin{proof}
See \cite[Theorem 1]{DI90}.
\end{proof}

\begin{proposition}[Summation formula]\label{prop:summation}
Let $r\ge1$ with $(r,c)=1$ and $X>0$. Then
\begin{multline*}
\sum_{\substack{n<X\\ n\equiv0\,(r)}}(X-n)\hpsi(n)\hf_n=\frac c{2\pi i^kr}\sum_{s\mid r}s\chi(s)\bpsi^{\,2}(s)\\
\times\sum_{m\ge1}\hrho_c(m)\hlam_s(m)\hf_m\Big(\frac Xm\Big)^{\frac{k+1}2}J_{k+1}\Big(\frac{4\pi}{cs}\sqrt{mX}\Big).
\end{multline*}
\end{proposition}

\begin{proof}
See \cite[Corollary of Theorem 1]{DI90}.
\end{proof}

\section{The dual bilinear form}

\begin{proposition}\label{prop:dual}
Let $f\in S_k(N,\chi)$, $k=\ell+\frac12$, $\ell\ge2$, and let $M,S\ge1$. Let $\gamma_m$ be complex numbers with $|\gamma_m|\ll1$
and let $\beta_s$ be complex numbers supported on odd square-free $s\le S$. Then
\[
\sum_{m\le M}\sum_{s\le S}\gamma_mf_m\beta_s\jac ms\ll_{f,\varepsilon}(MS)^{\varepsilon}M^{1/2}\big(M^{1/2}+S^{1/2}\big)\|\beta\|.
\]
\end{proposition}
\noindent
For comparison, \cite[Lemma 1]{DI90} with $\alpha_m=\gamma_mf_m$ gives $M^{1/2}(M^{1/2}+M^{1/4}S^{1/2})\|\beta\|$.

\begin{proof}
Every $m\ge1$ is uniquely $m=m_0q^2$ with $m_0$ square-free, and $q$ is uniquely $q=de$ with $d\mid N^\infty$ and $(e,N)=1$.
Writing $m_0=2^\iota m'$ with $\iota\in\{0,1\}$ and $m'$ odd, we get a unique representation $m=2^\iota m'd^2e^2$. For odd $s$,
\[
\jac ms=\jac2s^{\iota}\jac{m'}s\one_{(de,s)=1}.
\]
Fix $(\iota,d,e)$, put $Y=M/(2^\iota d^2e^2)$, $\alpha_{m'}=\gamma_mf_m$ with $m=2^\iota m'd^2e^2$ (for $m'$ odd and square-free),
and $\beta'_s=\beta_s\jac2s^{\iota}\one_{(de,s)=1}$, so that $|\beta'_s|\le|\beta_s|$. By the Cauchy-Schwarz's inequality over $s$ and Lemma~\ref{lem:HB},
\[
\Big|\sumst_{m'\le Y}\sumst_{s\le S}\alpha_{m'}\beta'_s\jac{m'}s\Big|\le\|\beta\|\Big(\sumst_{s\le S}\Big|\sumst_{m'\le Y}\alpha_{m'}
\jac{m'}s\Big|^2\Big)^{\frac12}\ll(MS)^{\varepsilon}(Y+S)^{1/2}\|\alpha\|\,\|\beta\|.
\]
Since $m_0=2^\iota m'$ is square-free and $m_0\le M/(d^2e^2)$, Lemma~\ref{lem:ram} gives
\[
\|\alpha\|^2\le\sum_{\substack{m_0\le M/(d^2e^2)\\ m_0\text{ square-free}}}|f_{m_0d^2e^2}|^2\ll\tau(e^2)^2d^2\cdot\frac M{d^2e^2}
=\frac{\tau(e^2)^2M}{e^2}.
\]
Summing over $\iota$, $d$ and $e$ (necessarily $de\le M^{1/2}$), the left side of the proposition is
\[
\ll(MS)^{\varepsilon}M^{1/2}\|\beta\|\sum_{\substack{d\mid N^\infty\\ d\le M^{1/2}}}\sum_{e\le M^{1/2}}\frac{\tau(e^2)}e
\Big(\frac{M^{1/2}}{de}+S^{1/2}\Big).
\]
The number of $d\mid N^\infty$ with $d\le M^{1/2}$ is $\mathrm{O}(M^{\omega(N)\varepsilon})$ and
$\sum_{e\le M^{1/2}}\tau(e^2)/e\ll M^\varepsilon$, which gives the result.
\end{proof}

\section{Proof of Theorem~\ref{thm:typeI}}
\noindent
Let $\cL$ denote the left side in Theorem~\ref{thm:typeI}.

\textbf{Step 1: transformation.} Since $(r,c)=1$ and $4\mid c$, the support of $a$ consists of odd square-free integers, and so
does the set of divisors $s$ of such $r$. Interchanging the finite sums and applying Proposition~\ref{prop:summation} to each
$r$,
\begin{align*}
\cL&=\sum_{r\le R}a_r\sum_{\substack{n<X\\ r\mid n}}(X-n)\hpsi(n)\hf_n\\
&=\frac c{2\pi i^k}\sum_{r\le R}\frac{a_r}r\sum_{s\mid r}s\chi(s)\bpsi^{\,2}(s)\sum_{m\ge1}\hrho_c(m)\hlam_s(m)\hf_m
\Big(\frac Xm\Big)^{\frac{k+1}2}J_{k+1}\Big(\frac{4\pi\sqrt{mX}}{cs}\Big).
\end{align*}
We write $r=st$, so that $s/r=1/t$, use \eqref{eq:gauss} and $\hf_m(X/m)^{(k+1)/2}=X^{(k+1)/2}m^{-1}f_m$, and obtain
\begin{equation}\label{eq:Lsplit}
\cL=\frac c{2\pi i^k}X^{\frac{k+1}2}\sum_{t\le R}\frac1tT_t,
\end{equation}
\[
T_t=\sum_{m\ge1}\sum_{s\le R/t}\frac{\hrho_c(m)}mf_m\,a_{st}\chi(s)\bpsi^{\,2}(s)\theta_ss^{1/2}\jac ms
J_{k+1}\Big(\frac{4\pi\sqrt{mX}}{cs}\Big).
\]
The double series converges absolutely by Lemma~\ref{lem:bessel}(i). Put $\|a^{(t)}\|^2=\sum_s|a_{st}|^2\le\|a\|^2$ and
$M_0=(cX)^8$. It suffices to prove
\begin{equation}\label{eq:Tt}
T_t\ll(cX)^{\varepsilon}c\big(R^{1/2}+\min(R,X^{1/2})\big)\|a\|
\end{equation}
uniformly in $t$, for then \eqref{eq:Lsplit} and $\sum_{t\le R}1/t\ll X^\varepsilon$ give the theorem.

\textbf{Step 2: the tail.} By $|\hrho_c(m)|\le c$ and $|J_{k+1}(y)|\ll y^{-1/2}$, the terms of $T_t$ with $m>M_0$ contribute
\[
\ll\sum_{m>M_0}\frac cm|f_m|\sum_{s\le R/t}|a_{st}|s^{1/2}\Big(\frac{cs}{\sqrt{mX}}\Big)^{1/2}
=c^{3/2}X^{-1/4}\sum_{s\le R/t}|a_{st}|s\sum_{m>M_0}|f_m|m^{-5/4}.
\]
By Cauchy's inequality $\sum_{s\le R/t}|a_{st}|s\le(R/t)^{3/2}\|a\|$, and by Lemma~\ref{lem:mean} and partial summation
$\sum_{m>M_0}|f_m|m^{-5/4}\ll M_0^{-1/4}=(cX)^{-2}$. Since $R\le X$ the tail is $\ll c^{-1/2}X^{-3/4}\|a\|\ll \|a\|$, which is
admissible in \eqref{eq:Tt}.

\textbf{Step 3: dyadic decomposition and separation of variables.} Let $M=2^j$ with $\frac12\le M\le M_0$ and $S=2^i$ with
$\frac12\le S\le R/t$, and let $T_t(M,S)$ be the part of $T_t$ with $M<m\le2M$, $S<s\le2S$. There are $\mathrm{O}(( cX)^\varepsilon)$ such
pairs and they cover all $(m,s)$ with $m\le M_0$. By Lemma~\ref{lem:bessel}(iii) with $\nu=k+1$ and $y=2\pi\sqrt{mX}/(cs)$, for
any $0<\sigma\le1$,
\[
J_{k+1}\Big(\frac{4\pi\sqrt{mX}}{cs}\Big)=\frac1{4\pi i}\int_{(\sigma)}G_{k+1}(v)\Big(\frac{2\pi\sqrt X}c\Big)^vm^{v/2}s^{-v}\,\mathrm{d}v.
\]
Inserting this into the finite sum $T_t(M,S)$ gives
\begin{equation}\label{eq:TMS}
T_t(M,S)=\frac1{4\pi i}\int_{(\sigma)}G_{k+1}(v)\Big(\frac{2\pi\sqrt X}c\Big)^v\,cM^{\frac\sigma2-1}S^{\frac12-\sigma}\,
\cB(v)\,\mathrm{d}v,
\end{equation}
\[
\cB(v)=\sum_{M<m\le2M}\ \sum_{S<s\le2S}\gamma_mf_m\beta_s\jac ms,
\]
where
\[
\gamma_m=\frac{\hrho_c(m)}c\,\frac{m^{\frac v2-1}}{M^{\frac\sigma2-1}},\qquad
\beta_s=a_{st}\chi(s)\bpsi^{\,2}(s)\theta_s\,\frac{s^{\frac12-v}}{S^{\frac12-\sigma}}.
\]
For $M<m\le2M$ and $\operatorname{Re}v=\sigma\le1$ we have $|\gamma_m|\le(m/M)^{\sigma/2-1}\ll1$; for $S<s\le2S$ we have
$|\beta_s|=|a_{st}|(s/S)^{1/2-\sigma}\ll |a_{st}|$; and $\beta_s$ is supported on odd square-free $s$.

\textbf{Step 4: the large sieve.} Proposition~\ref{prop:dual}, applied with $2M,2S$ in place of $M,S$ (and with $\gamma_m=0$,
$\beta_s=0$ outside the dyadic ranges), gives
\[
\cB(v)\ll M^{1/2}\big(M^{1/2}+S^{1/2}\big)\|a^{(t)}\|
\]
uniformly in $v$ on the line $\operatorname{Re}v=\sigma$. Since $\int_{(\sigma)}|G_{k+1}(v)|\,|\mathrm{d}v|\ll_\sigma1$ by
Lemma~\ref{lem:bessel}(iii), we get from \eqref{eq:TMS}
\begin{align}
T_t(M,S)&\ll_\sigma\Big(\frac{\sqrt X}c\Big)^\sigma cM^{\frac\sigma2-1}S^{\frac12-\sigma}M^{1/2}
\big(M^{1/2}+S^{1/2}\big)\|a^{(t)}\|\notag\\
&=c\Big(\frac{\sqrt{MX}}{cS}\Big)^\sigma \big(S^{1/2}+SM^{-1/2}\big)\|a^{(t)}\|.\label{eq:TMSbound}
\end{align}

\textbf{Step 5: choice of the contour.} We distinguish two cases.

\textbf{\emph{Case $\sqrt{MX}\ge cS$.}} Take $\sigma=\varepsilon$. Since $M\le M_0$ and $S\ge\frac12$, the factor
$\frac{\sqrt{MX}}{cS}\ll cX$. Moreover $SM^{-1/2}\ll S$ because $M\ge\frac12$, and
$SM^{-1/2}\le\sqrt X/c$ by the case assumption. Hence
\[
T_t(M,S)\ll \big(cS^{1/2}+\min(cS,X^{1/2})\big)\|a^{(t)}\|.
\]

\textbf{\emph{Case $\sqrt{MX}<cS$.}} With $\sigma=\varepsilon$ the first factor in \eqref{eq:TMSbound} is at most $1$ and we get
$T_t(M,S)\ll c(S^{1/2}+S)\|a^{(t)}\|$. With $\sigma=1$ we get
\[
T_t(M,S)\ll \Big(\frac{\sqrt{MX}}SS^{1/2}+\frac{\sqrt{MX}}S\cdot\frac S{M^{1/2}}\Big)\|a^{(t)}\|
\ll  \big(cS^{1/2}+X^{1/2}\big)\|a^{(t)}\|.
\]
Taking the better of the two bounds, again
\[
T_t(M,S)\ll \big(cS^{1/2}+\min(cS,X^{1/2})\big)\|a^{(t)}\|.
\]

\textbf{Step 6: conclusion.} Since $S\le R$, $\|a^{(t)}\|\le\|a\|$, and there are $\mathrm{O}((cX)^{\varepsilon})$ pairs $(M,S)$, Steps 2 and
5 give
\[
T_t\ll \big(cR^{1/2}+\min(cR,X^{1/2})\big)\|a\|\ll  c\big(R^{1/2}+\min(R,X^{1/2})\big)\|a\|,
\]
which is \eqref{eq:Tt}. By \eqref{eq:Lsplit},
\[\cL\ll c^2 \,X^{\frac{k+1}2}  \big(R^{1/2}+\min(R,X^{1/2})\big)\|a\|,\]
and renaming $\varepsilon$ completes the proof of Theorem~\ref{thm:typeI}. \qed

\begin{remark}\label{rem:pointwise}
Taking $a$ supported on a single $r$ and bounding the dual sum in Proposition~\ref{prop:summation} trivially (with
$|\hlam_s(m)|\le s^{1/2}(s,m)^{1/2}$, valid for all $s$) gives, for every $r$ co-prime to $c$, the pointwise bound of
\cite[Theorem 2]{DI90}, namely
\[
c^2(r\tau(r))^{1/2}X^{(k+1)/2}.
\]
Theorem~\ref{thm:typeI} is weaker than this for a single modulus and stronger on average once $R\ge X^{1/2}$.
\end{remark}

\section{Proof of Theorem~\ref{thm:vonmangoldt}}

We follow \cite[\S8]{DI90}, replacing \cite[(7)]{DI90} by Theorem~\ref{thm:typeI}. Besides Theorem~\ref{thm:typeI} we use the
following two results of \cite{DI90}.

\begin{lemma}[{\cite[Theorem 2, (58), (59)]{DI90}}]\label{lem:DIpointwise}
Let $c\equiv0\pmod N$, $\psi$ a character modulo $c$ and $X\ge2$. For $(r,c)=1$,
\[
\sum_{\substack{n\le X\\ n\equiv0\,(r)}}(X-n)\hpsi(n)\hf_n\ll c^2(r\tau(r))^{1/2}X^{\frac{k+1}2},
\]
and for every $r\ge1$,
\[
\sum_{\substack{n\le X\\ n\equiv0\,(r)}}\hpsi(n)\hf_n\log\frac nr\ll cX^{k/2}(\log X)^2 .
\]
\end{lemma}

\begin{lemma}[{\cite[(57)]{DI90}}]\label{lem:DIbilinear}
Let $(a_m)$ be supported on square-free integers and $(b_n)$ arbitrary. For $X,M\ge1$,
\[
\sum_{\substack{mn\le X\\ M<m\le2M}}a_mb_n\hf_{mn}\ll\Big(\sum_{\substack{mn\le2X\\ M<m\le2M}}|a_mb_n|^2\Big)^{\frac12}
\big(X^{\frac12}M^{-\frac12}+X^{\frac14}M^{\frac34}\big)X^{\frac{k-1}2+\varepsilon}.
\]
\end{lemma}

Let $\psi$ be primitive modulo $c\equiv0\pmod N$, so that $\hpsi(n)=\bpsi(n)\hpsi(1)$ for all $n$, with $|\hpsi(1)|=c^{1/2}$; in
particular $\hpsi(n)=0$ unless $(n,c)=1$. In this section implied constants may depend on $c$. Put $b_n=(1-n/X)\hpsi(n)$ and
\[
P(X)=\sum_{n\le X}b_n\hf_n\Lambda(n).
\]
It suffices to show $P(X)\ll X^{\frac{k+1}2-\frac1{16}+\varepsilon}$, since $\bpsi$ is an arbitrary primitive character modulo
$c$.
\noindent
Let $Q,R\ge1$ with $QR=X$. For $Q<n\le QR$ Vaughan's identity \cite{Va} reads
\[
\Lambda(n)=\sum_{\substack{r\mid n\\ r\le R}}\mu(r)\log\frac nr-\sum_{\substack{lm\mid n\\ l\le Q,\ m\le R}}\mu(m)\Lambda(l).
\]
For $n\le Q$ each of the three terms is at most $\tau(n)\log n$ in absolute value, so by Lemma~\ref{lem:mean} and the Cauchy-Schwarz's inequality
\[
P(X)=P_R(X)-\sum_L\sum_MP_{LM}(X)+\mathrm{O}\big(Q^{\frac{k+1}2}X^{\varepsilon}\big),
\]
where $L,M$ run over powers of $2$ with $L\le Q$, $M\le R$, and
\[
P_R=\sum_{r\le R}\mu(r)\sum_{\substack{n\le X\\ r\mid n}}b_n\hf_n\log\frac nr,\qquad
P_{LM}=\sum_{\substack{L<l\le2L\\ l\le Q}}\ \sum_{\substack{M<m\le2M\\ m\le R}}\Lambda(l)\mu(m)
\sum_{\substack{n\le X\\ lm\mid n}}b_n\hf_n .
\]
By Lemma~\ref{lem:DIpointwise} and partial summation, $P_R\ll RX^{k/2}$.

\textbf{\emph{First bound for} $P_{LM}$.} Split $P_{LM}=P'_{LM}+P''_{LM}$ according to whether $lm$ is square-free or not. In
$P'_{LM}$ we may assume $(lm,c)=1$ and collect $r=lm$ with coefficient $a_r=\sum_{lm=r}\Lambda(l)\mu(m)$, so that
$|a_r|\ll r^\varepsilon$, $a$ is supported on square-free $r\le4LM$ co-prime to $c$, and $\|a\|\ll(LM)^{1/2} X^\varepsilon$.
Theorem~\ref{thm:typeI}, divided by $X$, gives
\[
P'_{LM}\ll(LM)^{1/2}X^{\frac k2+\varepsilon}.
\]
In $P''_{LM}$ either $l=p^j$ with $j\ge2$, or $l=p$ divides $m$. Applying the first part of Lemma~\ref{lem:DIpointwise} to
each pair $(l,m)$ gives, as in \cite{DI90},
\[
P''_{LM}\ll X^{\frac{k-1}2+\varepsilon}\Big(\sum_{\substack{p^j\le2L\\ j\ge2}}\ \sum_{m\le2M}(p^jm)^{\frac12}
+\sum_{p\le2L}\ \sum_{\substack{m\le2M\\ p\mid m}}(pm)^{\frac12}\Big)\ll LM^{\frac32}X^{\frac{k-1}2+\varepsilon}.
\]
Hence
\begin{equation}\label{eq:first}
P_{LM}\ll X^{\frac{k+1}2+\varepsilon}\big((LM/X)^{1/2}+LM^{3/2}X^{-1}\big).
\end{equation}

\textbf{\emph{Second bound for} $P_{LM}$.} Writing $n=mn'$ and $1-mn'/X=X^{-1}\int_0^X\one_{mn'\le t}\,\mathrm{d}t$,
\[
P_{LM}=\frac{\hpsi(1)}X\int_0^X\sum_{\substack{mn'\le t\\ M<m\le2M}}A_mB_{n'}\hf_{mn'}\,\mathrm{d}t,
\]
with
\[
A_m=\mu(m)\bpsi(m)\one_{m\le R},\qquad B_{n'}=\bpsi(n')\sum_{\substack{l\mid n'\\ L<l\le2L,\ l\le Q}}\Lambda(l),
\]
so that $|B_{n'}|\ll {n'}^\varepsilon$. Since $A$ is supported on square-free integers, Lemma~\ref{lem:DIbilinear} applies for each $t$,
with $\sum_{mn'\le2t}|A_mB_{n'}|^2\ll t X^\varepsilon$, and gives
\begin{equation}\label{eq:second}
P_{LM}\ll X^{\frac{k+1}2+\varepsilon}\big(M^{-1/2}+M^{3/4}X^{-1/4}\big).
\end{equation}

\textbf{\emph{Conclusion.}} Let $1\le M_0\le R$. Using \eqref{eq:first} for $M\le M_0$ and \eqref{eq:second} for
$M_0<M\le R$,
\[
P(X)\ll X^{\frac{k+1}2+\varepsilon}\Big(RX^{-\frac12}+\Big(\frac{QM_0}X\Big)^{\frac12}+QM_0^{\frac32}X^{-1}+M_0^{-\frac12}
+R^{\frac34}X^{-\frac14}+\Big(\frac QX\Big)^{\frac{k+1}2}\Big).
\]
With $M_0=X^{1/8}$, $R=X^{1/4}$, $Q=X^{3/4}$ the six terms are $X^{-1/4}$, $X^{-1/16}$, $X^{-1/16}$, $X^{-1/16}$, $X^{-1/16}$
and $X^{-(k+1)/8}\le X^{-7/16}$. This proves Theorem~\ref{thm:vonmangoldt}. \qed

\section{Proof of Theorem~\ref{thm:primes}}

\begin{lemma}[Rankin--Selberg in short intervals]\label{lem:RS}
For $X\ge1$ and $X^{3/5}\le H\le X$,
\[
\sum_{X<n\le X+H}|f_n|^2\ll_fH.
\]
\end{lemma}

\begin{proof}
Since $y^k|f(z)|^2$ is $\Gamma_0(N)$-invariant, the Rankin--Selberg method applies to $f$ irrespective of the weight and
multiplier, and together with Landau's method it gives $\sum_{n\le X}|\hf_n|^2=c_fX^k+\mathrm{O}(X^{k-2/5})$; see
\cite{Ra,Se,CN}. Taking the difference at $X+H$ and $X$ and using $n^{k-1}\asymp X^{k-1}$ gives the claim.
\end{proof}

Let $a_n=\bpsi(n)\Lambda(n)\hf_n$, $A(x)=\sum_{n\le x}a_n$ and $A_1(x)=\int_0^xA(t)\,\mathrm{d}t=\sum_{n\le x}(x-n)a_n$.
Theorem~\ref{thm:vonmangoldt} (applied to $\bpsi$) gives $A_1(x)\ll x^{\frac{k+3}2-\frac1{16}+\varepsilon}$. For $0<H\le X$,
\[
HA(X)=A_1(X+H)-A_1(X)-\int_X^{X+H}\big(A(t)-A(X)\big)\,\mathrm{d}t,
\]
and $|A(t)-A(X)|\le\sum_{X<n\le X+H}|a_n|$ for $X\le t\le X+H$. By Cauchy's inequality and Lemma~\ref{lem:RS}, for
$H\ge X^{3/5}$,
\[
\sum_{X<n\le X+H}|a_n|\ll X^{\frac{k-1}2} H^{\frac12}\Big(\sum_{X<n\le X+H}|f_n|^2\Big)^{\frac12}\ll HX^{\frac{k-1}2}.
\]
Therefore
\[
A(X)\ll H^{-1}X^{\frac{k+3}2-\frac1{16}+\varepsilon}+HX^{\frac{k-1}2+\varepsilon},
\]
and the choice $H=X^{1-\frac1{32}}$ gives $A(X)\ll X^{\frac{k+1}2-\frac1{32}+\varepsilon}$. The contribution of prime powers
$p^j$, $j\ge2$, to $A(X)$ is $\ll X^{\frac{k-1}2+\frac34+\varepsilon}$ by the Cauchy-Schwarz's inequality and Lemma~\ref{lem:mean}. Partial
summation removes the weight $p^{(k-1)/2}\log p$ and yields $\sum_{p\le X}\bpsi(p)f_p\ll X^{\frac{31}{32}+\varepsilon}$. Since
$\psi$ was an arbitrary primitive character modulo $c$, Theorem~\ref{thm:primes} follows. \qed

\begin{remark}\label{rem:exponents}
If one prefers not to use Lemma~\ref{lem:RS}, the inequality $|S|^3\le8FG$ of \cite[\S8]{DI90} applied to
Theorem~\ref{thm:vonmangoldt} gives the exponent $1-\frac1{48}$ in Theorem~\ref{thm:primes}, using only Lemma~\ref{lem:mean}.
Applied to the original saving $X^{-1/52}$ of \cite{DI90}, the argument of this section with Lemma~\ref{lem:RS} would already
give $1-\frac1{104}$ in place of $1-\frac1{156}$.
\end{remark}

\section{The self-dual form \texorpdfstring{\eqref{eq:selfdual}}{(1.2)}}\label{sec:selfdual}

We will use the following estimate of Duke and Iwaniec.

\begin{lemma}[{\cite[(4)]{DI90}, \cite[(5)]{DI91}}]\label{lem:offdiag}
There is an integer $N_f\ge1$ with $N\mid N_f$, depending only on $f$, such that for square-free $r,s\ge1$ with $(rs,N_f)=1$,
$r\equiv s\pmod 4$ and $X\ge1$,
\[
\sum_{n\ge1}f_{rn}\overline{f_{sn}}\,e^{-n/X}\ll_{f,\varepsilon}\delta_{r,s}X+(rsX)^{1/2+\varepsilon}.
\]
\end{lemma}

\begin{proof}
See \cite[\S7]{DI90}; the proof uses Poincar\'e series, Kloosterman sums and Poisson summation.
\end{proof}

For $Z\ge1$ let $\cM_Z$ denote the set of square-free $m\le Z$ with $(m,N_f)=1$. Since $4\mid N\mid N_f$, all elements of
$\cM_Z$ are odd. Then we have the following:

\begin{proposition}\label{prop:sec7}
Let $X,Y\ge1$ and let $\{a_m\}$ be complex numbers supported on $\cM_Y$. Then
\begin{align}
\sum_{n\le X}\Big|\sum_m a_mf_{mn}\Big|^2&\ll(X+X^{1/2}Y^2)(XY)^{\varepsilon}\|a\|^2,\label{eq:DIbound}\\
\sum_{n\in\cM_X}\Big|\sum_m a_mf_{mn}\Big|^2&\ll(Y+Y^{1/2}X^2)(XY)^{\varepsilon}\|a\|^2,\label{eq:dualbound}\\
\sumsf_{n\le X}\Big|\sum_m a_mf_{mn}\Big|^2&\ll(XY)^{1+\varepsilon}\|a\|^2.\label{eq:trivial}
\end{align}
In particular \eqref{eq:selfdual} holds for $\{a_m\}$ supported on $\cM_Y$ and $n$ restricted to $\cM_X$ whenever
$\min(X,Y)\le\max(X,Y)^{1/4}$, which is Proposition~\ref{prop:partial}.
\end{proposition}

\begin{proof}
\textbf{Step 1: the bound \eqref{eq:DIbound}.} We write $a=a^{(1)}+a^{(3)}$, where $a^{(j)}_m=a_m$ if $m\equiv j\pmod 4$ and
$a^{(j)}_m=0$ otherwise. Since $|u+v|^2\le2|u|^2+2|v|^2$ and $\|a^{(j)}\|\le\|a\|$, it suffices to prove \eqref{eq:DIbound} when
all $m$ with $a_m\ne0$ are in one residue class modulo $4$. Since $e^{-n/X}\ge e^{-1}$ for $n\le X$, by positivity
\[
\sum_{n\le X}\Big|\sum_m a_mf_{mn}\Big|^2\le e\sum_{n\ge1}e^{-n/X}\Big|\sum_m a_mf_{mn}\Big|^2
= e\sum_{r,s}a_r\overline{a_s}\sum_{n\ge1}f_{rn}\overline{f_{sn}}\,e^{-n/X}.
\]
The interchange is fine since the sums over $r,s$ are finite and $|f_n|\ll n^{1/2}$ by Lemma~\ref{lem:mean}. Now
Lemma~\ref{lem:offdiag} applies to every pair $(r,s)$ here, so the right side is
\[
\ll X\sum_r|a_r|^2+X^{1/2+\varepsilon}\Big(\sum_{r\le Y}|a_r|\,r^{1/2+\varepsilon}\Big)^2 .
\]
By the Cauchy-Schwarz's inequality
$\big(\sum_{r\le Y}|a_r|r^{1/2+\varepsilon}\big)^2\ll \|a\|^2\sum_{r\le Y}r^{1+\varepsilon}\ll  Y^{2+\varepsilon}\|a\|^2$, so the
left side of \eqref{eq:DIbound} is $\ll(X+X^{1/2}Y^2)(XY)^{\varepsilon}\|a\|^2$, which gives \eqref{eq:DIbound} after renaming
$\varepsilon$.

\textbf{Step 2: the bound \eqref{eq:dualbound}.} This is the duality principle. Let $B$ denote the left side of
\eqref{eq:dualbound}, put $c_n=\overline{\sum_m a_mf_{mn}}$ for $n\in\cM_X$ and $c_n=0$ otherwise, so that $\|c\|^2=B$. By the
Cauchy-Schwarz's inequality
\[
B=\sum_{n}c_n\sum_m a_mf_{mn}=\sum_{m\le Y}a_m\sum_n c_nf_{nm}
\le\|a\|\Big(\sum_{m\le Y}\Big|\sum_n c_nf_{nm}\Big|^2\Big)^{1/2}.
\]
Since $\{c_n\}$ is supported on $\cM_X$, we can apply \eqref{eq:DIbound} with the roles of $(X,m)$ and $(Y,n)$ interchanged and
get
\[
\sum_{m\le Y}\Big|\sum_n c_nf_{nm}\Big|^2\ll(Y+Y^{1/2}X^2)(XY)^{\varepsilon}\|c\|^2 .
\]
Hence $B\ll\|a\|\,(Y+Y^{1/2}X^2)^{1/2}(XY)^{\varepsilon}B^{1/2}$, which is \eqref{eq:dualbound}.

\textbf{Step 3: the bound \eqref{eq:trivial}.} This is true for any $\{a_m\}$ supported on square-free $m\le Y$. By the
Cauchy-Schwarz's
inequality, $\tau(j)\ll j^{\varepsilon}$ and Lemma~\ref{lem:mean},
\[
\sumsf_{n\le X}\Big|\sum_m a_mf_{mn}\Big|^2\le\|a\|^2\sum_{n\le X}\sum_{m\le Y}|f_{mn}|^2
\le\|a\|^2\sum_{j\le XY}\tau(j)|f_j|^2\ll(XY)^{1+\varepsilon}\|a\|^2 .
\]

\textbf{Step 4: conclusion.} If $Y\le X^{1/4}$ then $X^{1/2}Y^2\le X$, so \eqref{eq:DIbound} gives \eqref{eq:selfdual}, since the
sum over $\cM_X$ is a part of the sum over $n\le X$. If $X\le Y^{1/4}$ then $Y^{1/2}X^2\le Y$ and \eqref{eq:dualbound} gives
\eqref{eq:selfdual}.
\end{proof}

\begin{remark}\label{rem:sqfree}
(a) If we write $Y=X^{\theta}$ with $\frac14\le\theta\le1$ (the case $\theta\ge1$ is symmetric), then the best bound in
Proposition~\ref{prop:sec7} is larger than $X+Y\asymp X$ by the factor $X^{2\theta-1/2}$ for $\frac14\le\theta\le\frac12$, and by
$X^{\theta}$ for $\frac12\le\theta\le1$. So for $X=Y$ we only have the trivial bound $X^2$ instead of $X$.

(b) Now we show that in \eqref{eq:selfdual} the integers $n$ have to be square-free. Let $f$ be an eigenfunction of $T(p^2)$ for
all $p\nmid N_f$ with $T(p^2)f=\omega_pf$, and put $\lambda_p=\omega_pp^{-(\ell-1/2)}$. For square-free $m$ and $p\nmid N_f$ we
have $\hf_{m/p^2}=0$, so \eqref{eq:hecke} with $n=m$ gives, after normalizing,
\[
f_{mp^2}=\Big(\lambda_p-\chi_1(p)\jac mp p^{-1/2}\Big)f_m ,
\]
which is also true for $p\mid m$ since then $(\frac mp)=0$. Take $a_m=\overline{f_m}$ for $m\in\cM_Y$, so that
$\|a\|^2=S_Y:=\sum_{m\in\cM_Y}|f_m|^2$. Then for $p\nmid N_f$ with $p\ge 17$,
\[
\Big|\sum_m a_mf_{mp^2}\Big|=\Big|\lambda_pS_Y-\chi_1(p)p^{-1/2}\sum_m\jac mp|f_m|^2\Big|\ge\Big(|\lambda_p|-\tfrac14\Big)S_Y .
\]
The $\lambda_p$ are the normalized Hecke eigenvalues of the Shimura lift of $f$, which is a cusp form of weight $2\ell$. So
$|\lambda_p|\le2$ by Deligne's theorem \cite{De}, and $\sum_{p\le P}|\lambda_p|^2=(1+\mathrm{o}(1))\pi(P)$ by the prime number theorem for
its Rankin--Selberg $L$-function. Hence $|\lambda_p|\ge\frac12$ for at least $(\frac3{16}+\mathrm{o}(1))\pi(P)$ primes $p\le P$, and
taking only $n=p^2$ for such $p$ we get
\[
\sum_{n\le X}\Big|\sum_m a_mf_{mn}\Big|^2\ \ge\ \frac{S_Y^2}{16}\,\#\big\{p\le X^{1/2}:\ p\nmid N_f,\ p\ge17,\ |\lambda_p|\ge\tfrac12\big\}
\ \gg\ \frac{X^{1/2}}{\log X}\,S_Y\,\|a\|^2 .
\]
If moreover $S_Y\gg Y$, which we expect whenever the coefficients of $f$ at square-free integers co-prime to $N_f$ are not all
zero, then the left side is $\gg X^{1/2}Y(\log X)^{-1}\|a\|^2$. For $Y=X^{3/4}$ this is $X^{5/4}(\log X)^{-1}\|a\|^2$, while
$(X+Y)(XY)^{\varepsilon}\|a\|^2\asymp X^{1+\varepsilon}\|a\|^2$. Therefore:
\begin{itemize}[leftmargin=*]
\item \eqref{eq:selfdual} is false without the condition that $n$ is square-free;
\item the term $X^{1/2}Y^2$ in \eqref{eq:DIbound} can at most be improved to $X^{1/2}Y$;
\item any argument which, like the proof of \eqref{eq:DIbound}, first removes the condition that $n$ is square-free can give
\eqref{eq:selfdual} at most for $Y\le X^{1/2}$. So for $Y\ge X^{1/2+\delta}$ a proof of \eqref{eq:selfdual} has to use that $n$
is square-free in an essential way.
\end{itemize}

(c) For $X^{1/4}<Y\le X^{1/2}$ the proof of \eqref{eq:DIbound} would give \eqref{eq:selfdual} if one could show cancellation on
average in the off-diagonal terms, namely
\[
\sum_{r\ne s}a_r\overline{a_s}\sum_{n\ge1}f_{rn}\overline{f_{sn}}\,e^{-n/X}\ll X^{1+\varepsilon}\|a\|^2 .
\]
In \cite{DI90} these terms are expressed by the Kloosterman and the Gauss-Ramanujan sums. By (b) this method cannot go beyond
$Y\approx X^{1/2}$.
\end{remark}

\end{document}